\documentclass[preprint,12pt]{elsarticle}
\usepackage{amsmath,amssymb,amsthm,mathtools}
\usepackage{booktabs}
\usepackage[colorlinks=true,allcolors=blue]{hyperref}

\numberwithin{equation}{section}

\theoremstyle{plain}
\newtheorem{theorem}{Theorem}[section]
\newtheorem{lemma}[theorem]{Lemma}
\newtheorem{proposition}[theorem]{Proposition}
\newtheorem{corollary}[theorem]{Corollary}

\theoremstyle{definition}
\newtheorem{definition}[theorem]{Definition}

\theoremstyle{remark}
\newtheorem{remark}[theorem]{Remark}

\DeclareMathOperator{\tr}{tr}
\DeclareMathOperator{\adj}{adj}

\newcommand{\Itens}{\mathcal{I}_{\times}}
\newcommand{\Istrong}{\mathcal{I}_{\boxtimes}}
\newcommand{\Icart}{\mathcal{I}_{\square}}

\journal{Discrete Applied Mathematics}

\begin{document}

\begin{frontmatter}

\title{A unified spectral approach to spanning trees of tensor, Cartesian, and strong graph products}

\author{M.~A.~Morsy}
\ead{muhammedalaa@aucegypt.edu}
\affiliation{organization={Mathematics and Actuarial Science Department, American University in Cairo},
            city={Cairo},
            country={Egypt}}

\begin{abstract}
We study the number of spanning trees $\tau$ of the tensor (direct), strong and Cartesian products of two connected graphs. For irregular factors the Laplacian $L_{G\times H}=D_G\otimes D_H-A_G\otimes A_H$ of the tensor product is neither a Kronecker sum nor a Kronecker product of $L_G$ and $L_H$. We work instead with the one-parameter family $C_G(t)=(D_G+tI)^{-1/2}(A_G+tI)(D_G+tI)^{-1/2}$, which is multiplicative for the tensor product at $t=0$ and for the strong product at $t=1$. Together with a Matrix--Tree formula for $C_G(t)$ that holds for every $t\ge 0$, this gives, for arbitrary connected factors, exact identities of the form
\[
\tau(\text{product})=(\text{degree prefactor})\cdot\tau(G)\tau(H)\cdot(\text{interaction factor}),
\]
and the Cartesian product fits the same pattern. We then prove sharp upper bounds for the three interaction factors. In particular, the tensor interaction factor never exceeds $(1-1/N)^N<e^{-1}$ with $N=(p-1)(q-1)$, with equality exactly when both factors are complete, and the strong interaction factor is at most $e^{-s_Gs_H}\le 1$, where $s_G=\sum_v (d_G(v)+1)^{-1}-1$. These bounds yield explicit upper bounds on $\tau$ for all three products. All identities and bounds are checked numerically on regular, irregular and random graphs.
\end{abstract}


\end{frontmatter}

\section{Introduction}

The number of spanning trees $\tau(G)$ of a connected graph $G$ is a classical invariant and a standard measure of the reliability of a network. By Kirchhoff's Matrix--Tree theorem \cite{Kirchhoff1847}, $\tau(G)$ equals every cofactor of the Laplacian $L_G=D_G-A_G$; equivalently, if $0=\mu_1\le\mu_2\le\cdots\le\mu_p$ are the Laplacian eigenvalues of $G$, then
\[
\tau(G)=\frac1p\prod_{i=2}^p\mu_i .
\]
Large networks are frequently built as products of smaller ones \cite{HammackImrichKlavzar2011}, which makes it natural to ask how $\tau$ behaves under the standard graph products.

For the Cartesian product the answer is classical: $L_{G\square H}$ is the Kronecker sum of $L_G$ and $L_H$, so if $0=\nu_1\le\cdots\le\nu_q$ are the Laplacian eigenvalues of $H$, its spectrum is $\{\mu_i+\nu_j\}$ \cite{Merris1994}. For the tensor and strong products the situation is different. The Laplacian
\[
L_{G\times H}=D_G\otimes D_H-A_G\otimes A_H
\]
is not determined by the Laplacian spectra of the factors unless the factors are regular, and the same is true for the strong product. Barik, Bapat and Pati \cite{BarikBapatPati2015} describe the Laplacian spectra of these products only in particular cases, and Sayama \cite{Sayama2016} and Ba\v{s}i\'c, Arsi\'c and Obradovi\'c \cite{BasicArsicObradovic2021} develop methods that \emph{estimate} them. Consequently, exact spanning-tree counts for tensor and strong products are mostly available for special families: products of complete and complete bipartite graphs \cite{Daoud2013,Daoud2014}, and strong products of paths, cycles and chains with $K_2$ \cite{PanLi2019,He2020}. Many of the latter computations go through the normalized Laplacian and the formula of Chung \cite{Chung1997} expressing $\tau(G)$ through normalized Laplacian eigenvalues; see also \cite{ChenZhang2007,HuangLi2015}.

In this paper we give exact formulas valid for \emph{arbitrary} connected factors. The method combines three ingredients, none of which is deep on its own:
\begin{enumerate}
\item the family $C_G(t)=N_G(t)^{-1/2}M_G(t)N_G(t)^{-1/2}$, with $M_G(t)=A_G+tI$ and $N_G(t)=D_G+tI$;
\item a Matrix--Tree formula for $C_G(t)$ valid for every $t\ge0$ (Proposition~\ref{prop:MT}), which reduces to Chung's formula at $t=0$;
\item the identities $C_{G\times H}(0)=C_G(0)\otimes C_H(0)$ and $C_{G\boxtimes H}(1)=C_G(1)\otimes C_H(1)$.
\end{enumerate}
The first identity in (3) follows directly from the mixed-product rule, and the Kronecker structure of the normalized matrices of a direct product has already been used to approximate Laplacian spectra \cite{BasicArsicObradovic2021}. The second reflects the well-known fact that the strong product is the direct product of the factors after a loop is added at every vertex \cite{HammackImrichKlavzar2011}. The contribution of this paper is to combine these facts into a single framework. In each case the result has the form
\[
\tau(\text{product})=(\text{degree prefactor})\cdot\tau(G)\tau(H)\cdot(\text{interaction factor}),
\]
where the interaction factor is a double product over the nontrivial spectra of the two factors (Theorems~\ref{thm:tensor}, \ref{thm:strong} and~\ref{thm:cartesian}). The main new results are sharp upper bounds for the three interaction factors (Theorems~\ref{thm:bound-tensor}, \ref{thm:bound-strong} and~\ref{thm:bound-cart}), whose equality cases are exactly the complete graphs. As a consequence we obtain explicit upper bounds on $\tau$ for all three products (Corollary~\ref{cor:tau-bounds}).

The paper is organized as follows. Section~\ref{sec:products} recalls the three products. Section~\ref{sec:norm} introduces $C_G(t)$, and Section~\ref{sec:MT} proves the Matrix--Tree formula for it. Section~\ref{sec:factor} records two factorization identities. Sections~\ref{sec:tensor}--\ref{sec:cart} treat the tensor, strong and Cartesian products. Section~\ref{sec:bound} contains the sharp bounds, and Section~\ref{sec:relate} discusses the relation between the three interaction factors. Section~\ref{sec:numerics} reports numerical checks.

\section{Graphs and their products}\label{sec:products}

Throughout, $G$ and $H$ are finite, simple, connected graphs with at least two vertices, so in particular they have no isolated vertices. We write
\[
p=|V(G)|,\qquad q=|V(H)|,\qquad m_G=|E(G)|,\qquad m_H=|E(H)|,\qquad N=(p-1)(q-1).
\]

\begin{definition}\label{def:products}
All three products have vertex set $V(G)\times V(H)$.
\begin{itemize}
\item In the \emph{tensor product} $G\times H$, $(u,v)\sim(u',v')$ if and only if $uu'\in E(G)$ and $vv'\in E(H)$.
\item In the \emph{Cartesian product} $G\square H$, $(u,v)\sim(u',v')$ if and only if either $u=u'$ and $vv'\in E(H)$, or $v=v'$ and $uu'\in E(G)$.
\item In the \emph{strong product} $G\boxtimes H$, $(u,v)\sim(u',v')$ if and only if the two vertices are adjacent in $G\times H$ or in $G\square H$.
\end{itemize}
\end{definition}

\begin{lemma}\label{lem:adjacency}
The adjacency and degree matrices of the three products are
\begin{align}
A_{G\times H}&=A_G\otimes A_H, & D_{G\times H}&=D_G\otimes D_H, \label{eq:tens-AD}\\
A_{G\square H}&=A_G\otimes I_q+I_p\otimes A_H, & D_{G\square H}&=D_G\otimes I_q+I_p\otimes D_H, \label{eq:cart-AD}\\
A_{G\boxtimes H}&=A_{G\times H}+A_{G\square H}, & D_{G\boxtimes H}&=D_{G\times H}+D_{G\square H}. \label{eq:strong-AD}
\end{align}
\end{lemma}

\begin{proof}
The nonzero entries of $A_G\otimes A_H$ in the row of $(u,v)$ are exactly the pairs $(u',v')$ with $uu'\in E(G)$ and $vv'\in E(H)$, and there are $d_G(u)d_H(v)$ of them. In the Cartesian product, a neighbour of $(u,v)$ differs from it in exactly one coordinate, which gives the two summands in \eqref{eq:cart-AD}. For the strong product, tensor adjacency changes both coordinates and Cartesian adjacency changes exactly one, so the two edge sets are disjoint and the matrices add.
\end{proof}

In coordinates, \eqref{eq:strong-AD} reads
\begin{equation}\label{eq:strong-deg}
d_{G\boxtimes H}(u,v)=d_G(u)d_H(v)+d_G(u)+d_H(v)=(d_G(u)+1)(d_H(v)+1)-1 .
\end{equation}

The Cartesian and strong products of connected graphs are connected, since $G\square H$ is a spanning subgraph of $G\boxtimes H$ and one can move between any two vertices of $G\square H$ one coordinate at a time. For the tensor product we have the following classical result.

\begin{theorem}[Weichsel \cite{Weichsel}]\label{thm:weichsel}
Let $G$ and $H$ be connected. Then $G\times H$ is connected if and only if at least one of $G,H$ is non-bipartite. If both are bipartite, $G\times H$ has exactly two components.
\end{theorem}

We use the convention $\tau=0$ for disconnected graphs.

\section{\texorpdfstring{The family $C_G(t)$}{The family C\_G(t)}}\label{sec:norm}

The degree matrix of a tensor product factors as $D_G\otimes D_H$, but $L_{G\times H}$ is not a Kronecker combination of $L_G$ and $L_H$. We therefore remove the degrees by a diagonal congruence, shifting by a multiple of the identity so that the strong product is covered as well.

\begin{definition}\label{def:CGt}
For $t\ge 0$ let
\[
M_G(t)=A_G+tI,\qquad N_G(t)=D_G+tI,\qquad
C_G(t)=N_G(t)^{-1/2}M_G(t)N_G(t)^{-1/2}.
\]
For $t=0$ this is the normalized adjacency matrix $D_G^{-1/2}A_GD_G^{-1/2}=I-\mathcal L_G$, where $\mathcal L_G$ is the normalized Laplacian \cite{Chung1997}.
\end{definition}

\begin{lemma}\label{lem:topeigen}
For every $t\ge 0$, the matrix $C_G(t)$ is symmetric, all its eigenvalues lie in $[-1,1]$, and $1$ is a simple eigenvalue with eigenvector $N_G(t)^{1/2}\mathbf 1$.
\end{lemma}

\begin{proof}
Symmetry is clear. Since $M_G(t)\mathbf 1=N_G(t)\mathbf 1$, we have $C_G(t)N_G(t)^{1/2}\mathbf 1=N_G(t)^{-1/2}M_G(t)\mathbf 1=N_G(t)^{1/2}\mathbf 1$. Moreover $C_G(t)$ is similar to $N_G(t)^{-1}M_G(t)$, which is nonnegative, row-stochastic and irreducible because $G$ is connected. By the Perron--Frobenius theorem \cite{HornJohnson}, its spectral radius is $1$ and the eigenvalue $1$ is simple.
\end{proof}

We write the eigenvalues of $C_G(t)$ as $1=\gamma_1(t)>\gamma_2(t)\ge\cdots\ge\gamma_p(t)\ge -1$. We set $\theta_i=\gamma_i^G(0)$ and $\alpha_i=\gamma_i^G(1)$ for $G$, and $\phi_j=\gamma_j^H(0)$ and $\beta_j=\gamma_j^H(1)$ for $H$.

\section{\texorpdfstring{A Matrix--Tree formula for $C_G(t)$}{A Matrix-Tree formula for C\_G(t)}}\label{sec:MT}

The link with the Laplacian is the identity
\begin{equation}\label{eq:bridge}
L_G=N_G(t)-M_G(t)=N_G(t)^{1/2}\bigl(I-C_G(t)\bigr)N_G(t)^{1/2}.
\end{equation}
Both sides are singular, so we compare principal minors. We need the following standard fact.

\begin{lemma}\label{lem:adjugate}
Let $M$ be a real symmetric $n\times n$ matrix of rank $n-1$ with eigenvalues $0=\lambda_1,\lambda_2,\dots,\lambda_n$, and let $u$ be a unit vector spanning $\ker M$. Then
\[
\adj(M)=\Bigl(\prod_{i=2}^n\lambda_i\Bigr)uu^{\top},
\qquad\text{so}\qquad
\det M_{(k)}=\Bigl(\prod_{i=2}^n\lambda_i\Bigr)u_k^2
\]
for every $k$, where $M_{(k)}$ is obtained from $M$ by deleting row and column $k$.
\end{lemma}

\begin{proof}
Since $M\adj(M)=\det(M)I=0$, every column of $\adj(M)$ lies in $\ker M=\operatorname{span}(u)$, and $\adj(M)$ is symmetric, so $\adj(M)=c\,uu^{\top}$ for some scalar $c$. By the matrix determinant lemma \cite{HornJohnson}, $\det(M+uu^{\top})=\det M+u^{\top}\adj(M)u=c$. On the other hand, $M+uu^{\top}$ has eigenvalue $1$ on $u$ and acts as $M$ on $u^{\perp}$, so $\det(M+uu^{\top})=\prod_{i\ge2}\lambda_i$. Finally, $\det M_{(k)}=\adj(M)_{kk}$.
\end{proof}

\begin{proposition}\label{prop:MT}
For $t\ge0$ let
\[
Q_G(t)=\det N_G(t)=\prod_{v\in V(G)}(d_G(v)+t),\qquad \sigma_G(t)=\tr N_G(t)=2m_G+pt.
\]
Then
\begin{equation}\label{eq:MT}
\tau(G)=\frac{Q_G(t)}{\sigma_G(t)}\prod_{i=2}^p\bigl(1-\gamma_i(t)\bigr).
\end{equation}
\end{proposition}

\begin{proof}
Let $M=I-C_G(t)$. By Lemma~\ref{lem:topeigen}, $M$ has rank $p-1$ and nonzero eigenvalues $1-\gamma_i(t)$, $i\ge 2$, and $\ker M$ is spanned by the unit vector $u=N_G(t)^{1/2}\mathbf 1/\sqrt{\sigma_G(t)}$, for which $u_k^2=(d_G(k)+t)/\sigma_G(t)$. For a diagonal matrix $\Delta$ one has $(\Delta M\Delta)_{(k)}=\Delta_{(k)}M_{(k)}\Delta_{(k)}$. Applying this to \eqref{eq:bridge} with $\Delta=N_G(t)^{1/2}$ and using Lemma~\ref{lem:adjugate},
\[
\tau(G)=\det (L_G)_{(k)}=\frac{Q_G(t)}{d_G(k)+t}\det M_{(k)}
=\frac{Q_G(t)}{d_G(k)+t}\cdot\frac{d_G(k)+t}{\sigma_G(t)}\prod_{i=2}^p\bigl(1-\gamma_i(t)\bigr),
\]
which is \eqref{eq:MT}.
\end{proof}

\begin{remark}
At $t=0$, since $1-\theta_i$ are the nonzero normalized Laplacian eigenvalues, \eqref{eq:MT} is Chung's formula $\tau(G)=\prod_v d_G(v)\prod_{i\ge2}(1-\theta_i)/(2m_G)$ \cite{Chung1997}. Proposition~\ref{prop:MT} extends it to the shifted matrices $C_G(t)$. We will use the notation
\[
P_G:=Q_G(0)=\prod_v d_G(v),\quad \sigma_G(0)=2m_G,\qquad
Q_G:=Q_G(1)=\prod_v (d_G(v)+1),\quad \sigma_G(1)=2m_G+p.
\]
\end{remark}

\section{Two factorization identities}\label{sec:factor}

Products indexed by pairs $(i,j)\ne(1,1)$ split over the three disjoint index sets $\{(i,1):i\ge2\}$, $\{(1,j):j\ge2\}$ and $\{(i,j):i,j\ge2\}$. This gives the following identities immediately.

\begin{lemma}\label{lem:punct}
If $a_1=b_1=1$, then
\[
\prod_{(i,j)\ne(1,1)}(1-a_ib_j)=\prod_{i=2}^p(1-a_i)\prod_{j=2}^q(1-b_j)\prod_{i=2}^p\prod_{j=2}^q(1-a_ib_j).
\]
If $\mu_1=\nu_1=0$, then
\[
\prod_{(i,j)\ne(1,1)}(\mu_i+\nu_j)=\prod_{i=2}^p\mu_i\prod_{j=2}^q\nu_j\prod_{i=2}^p\prod_{j=2}^q(\mu_i+\nu_j).
\]
\end{lemma}

\section{The tensor product}\label{sec:tensor}

\begin{lemma}\label{lem:tensor-mult}
$C_{G\times H}(0)=C_G(0)\otimes C_H(0)$. Hence the eigenvalues of $C_{G\times H}(0)$ are $\theta_i\phi_j$, $1\le i\le p$, $1\le j\le q$.
\end{lemma}

\begin{proof}
By \eqref{eq:tens-AD} and the mixed-product rule, $(D_G\otimes D_H)^{-1/2}(A_G\otimes A_H)(D_G\otimes D_H)^{-1/2}=C_G(0)\otimes C_H(0)$. No regularity assumption is needed.
\end{proof}

\begin{theorem}\label{thm:tensor}
For all connected graphs $G,H$,
\begin{equation}\label{eq:tensor}
\tau(G\times H)=P_G^{\,q-1}P_H^{\,p-1}\,\tau(G)\tau(H)\,\Itens(G,H),
\qquad
\Itens(G,H)=\prod_{i=2}^p\prod_{j=2}^q(1-\theta_i\phi_j).
\end{equation}
\end{theorem}

\begin{proof}
Assume first that $G\times H$ is connected. Proposition~\ref{prop:MT} at $t=0$, applied to $G\times H$ together with Lemma~\ref{lem:tensor-mult}, gives
\[
\tau(G\times H)=\frac{P_{G\times H}}{2m_{G\times H}}\prod_{(i,j)\ne(1,1)}(1-\theta_i\phi_j),
\qquad P_{G\times H}=P_G^{\,q}P_H^{\,p},\quad 2m_{G\times H}=(2m_G)(2m_H).
\]
By Lemma~\ref{lem:punct} and Proposition~\ref{prop:MT} applied to $G$ and to $H$, the double product equals
\[
\frac{2m_G}{P_G}\tau(G)\cdot\frac{2m_H}{P_H}\tau(H)\cdot\Itens(G,H),
\]
and \eqref{eq:tensor} follows. If $G\times H$ is disconnected, then $G$ and $H$ are both bipartite by Theorem~\ref{thm:weichsel}. Then $\theta_p=\phi_q=-1$ \cite[Ch.~1]{Chung1997}, so $\Itens(G,H)$ contains the factor $1-\theta_p\phi_q=0$, and both sides of \eqref{eq:tensor} vanish.
\end{proof}

\begin{remark}
Two examples. For $G=K_2$ and $H=K_3$ we have $\theta=(1,-1)$ and $\phi=(1,-\tfrac12,-\tfrac12)$, so \eqref{eq:tensor} gives $1^2\cdot 8\cdot 1\cdot 3\cdot(1-\tfrac12)^2=6=\tau(C_6)$, as it should, since $K_2\times K_3\cong C_6$. For the irregular example $K_{1,3}\times K_3$, \eqref{eq:tensor} gives $3456$, which agrees with a direct cofactor computation.
\end{remark}

\section{The strong product}\label{sec:strong}

\begin{lemma}\label{lem:strong-mult}
$M_{G\boxtimes H}(1)=M_G(1)\otimes M_H(1)$ and $N_{G\boxtimes H}(1)=N_G(1)\otimes N_H(1)$. Consequently $C_{G\boxtimes H}(1)=C_G(1)\otimes C_H(1)$, and the eigenvalues of $C_{G\boxtimes H}(1)$ are $\alpha_i\beta_j$.
\end{lemma}

\begin{proof}
By \eqref{eq:strong-AD}, $A_{G\boxtimes H}+I_{pq}=A_G\otimes A_H+A_G\otimes I_q+I_p\otimes A_H+I_p\otimes I_q=(A_G+I_p)\otimes(A_H+I_q)$, and by \eqref{eq:strong-deg}, $D_{G\boxtimes H}+I_{pq}=(D_G+I_p)\otimes(D_H+I_q)$. Since both factors are positive definite diagonal matrices, $(N_G\otimes N_H)^{-1/2}=N_G^{-1/2}\otimes N_H^{-1/2}$, and the claim follows from the mixed-product rule.
\end{proof}

\begin{theorem}\label{thm:strong}
For all connected graphs $G,H$,
\begin{equation}\label{eq:strong}
\tau(G\boxtimes H)=Q_G^{\,q-1}Q_H^{\,p-1}\,\tau(G)\tau(H)\,\Istrong(G,H),
\qquad
\Istrong(G,H)=\prod_{i=2}^p\prod_{j=2}^q(1-\alpha_i\beta_j).
\end{equation}
\end{theorem}

\begin{proof}
$G\boxtimes H$ is connected, so Proposition~\ref{prop:MT} at $t=1$ applies. With $Q_{G\boxtimes H}=Q_G^{\,q}Q_H^{\,p}$ and $\sigma_{G\boxtimes H}(1)=\sigma_G(1)\sigma_H(1)$ (both from Lemma~\ref{lem:strong-mult}), the argument is identical to the proof of Theorem~\ref{thm:tensor}.
\end{proof}

As a check, for complete graphs we have $C_{K_p}(1)=\frac1pJ$, so $\alpha_i=0$ for $i\ge2$ and $\Istrong=1$, and \eqref{eq:strong} gives $\tau(K_p\boxtimes K_q)=p^{p(q-1)}q^{q(p-1)}p^{p-2}q^{q-2}=(pq)^{pq-2}=\tau(K_{pq})$.

\section{The Cartesian product}\label{sec:cart}

Let $0=\mu_1\le\mu_2\le\cdots\le\mu_p$ and $0=\nu_1\le\cdots\le\nu_q$ be the Laplacian eigenvalues of $G$ and $H$. Since $L_{G\square H}=L_G\otimes I_q+I_p\otimes L_H$, the Laplacian eigenvalues of $G\square H$ are $\mu_i+\nu_j$ \cite{Merris1994}.

\begin{theorem}\label{thm:cartesian}
For all connected graphs $G,H$,
\begin{equation}\label{eq:cart}
\tau(G\square H)=\tau(G)\tau(H)\,\Icart(G,H),\qquad \Icart(G,H)=\prod_{i=2}^p\prod_{j=2}^q(\mu_i+\nu_j).
\end{equation}
\end{theorem}

\begin{proof}
By the Matrix--Tree theorem and Lemma~\ref{lem:punct}, $\tau(G\square H)=\frac1{pq}\prod_{i\ge2}\mu_i\prod_{j\ge2}\nu_j\,\Icart(G,H)$, and $\prod_{i\ge2}\mu_i=p\,\tau(G)$, $\prod_{j\ge2}\nu_j=q\,\tau(H)$.
\end{proof}

For example, $K_2\square K_3$ is the triangular prism, and \eqref{eq:cart} gives $1\cdot3\cdot(2+3)^2=75$.

\section{Sharp bounds on the interaction factors}\label{sec:bound}

Lemma~\ref{lem:topeigen} gives $0\le 1-a_ib_j\le2$ for $a=\gamma^G(t)$, $b=\gamma^H(t)$, and hence the crude bound $\Itens,\Istrong\le 2^{N}$. Here we show that much stronger bounds hold, and we identify their extremal graphs. The key observation is that the traces of $C_G(0)$, $C_G(1)$ and $L_G$ are explicit.

\begin{lemma}\label{lem:traces}
Let $s_G=\sum_{v\in V(G)}\frac1{d_G(v)+1}-1$. Then
\begin{enumerate}
\item $\sum_{i=2}^p\theta_i=-1$, $\sum_{i=2}^p\alpha_i=s_G$ and $\sum_{i=2}^p\mu_i=2m_G$;
\item $s_G\ge 0$, with equality if and only if $G=K_p$;
\item $\alpha_i>-1$ for all $i$.
\end{enumerate}
\end{lemma}

\begin{proof}
(1) The diagonal of $C_G(0)$ is zero and the diagonal entries of $C_G(1)$ are $1/(d_G(v)+1)$. Subtracting the top eigenvalue $1$ gives the first two sums, and the third is $\tr L_G$. \\
(2) Since $d_G(v)\le p-1$ for every $v$, we have $\sum_v (d_G(v)+1)^{-1}\ge 1$, with equality if and only if every vertex has degree $p-1$. \\
(3) $I+C_G(1)=N_G(1)^{-1/2}(D_G+A_G+2I)N_G(1)^{-1/2}$, and $D_G+A_G$ is positive semidefinite because $x^{\top}(D_G+A_G)x=\sum_{uv\in E(G)}(x_u+x_v)^2$. Hence $I+C_G(1)$ is positive definite.
\end{proof}

\begin{lemma}\label{lem:flat}
Let $t\ge0$. If $\gamma_2(t)=\cdots=\gamma_p(t)$, then $G$ is complete. The same conclusion holds if $\mu_2=\cdots=\mu_p$.
\end{lemma}

\begin{proof}
Let $c$ be the common value, so $c<1$. By the spectral theorem, $C_G(t)=cI+(1-c)uu^{\top}$, where $u=N_G(t)^{1/2}\mathbf 1/\sqrt{\sigma_G(t)}$ has all entries positive. If $x\ne y$ are nonadjacent, then $C_G(t)_{xy}=0$, while the right-hand side has $(x,y)$ entry $(1-c)u_xu_y>0$, a contradiction. For the Laplacian, $L_G=\mu_2(I-\frac1pJ)$ has every off-diagonal entry nonzero, so again $G$ is complete.
\end{proof}

\begin{theorem}[Tensor product]\label{thm:bound-tensor}
For all connected $G,H$,
\[
0\le \Itens(G,H)\le\Bigl(1-\frac1N\Bigr)^{N}<e^{-1}.
\]
The lower bound is attained if and only if $G$ and $H$ are both bipartite. The upper bound is attained if and only if $G$ and $H$ are both complete.
\end{theorem}

\begin{proof}
All factors $1-\theta_i\phi_j$ with $i,j\ge2$ are nonnegative. A factor vanishes if and only if $\theta_i\phi_j=1$. Since $\theta_i,\phi_j<1$ for $i,j\ge2$, this happens if and only if $\theta_i=\phi_j=-1$, that is, if and only if both graphs are bipartite \cite[Ch.~1]{Chung1997}. By Lemma~\ref{lem:traces},
\[
\sum_{i,j\ge2}(1-\theta_i\phi_j)=N-\Bigl(\sum_{i\ge2}\theta_i\Bigr)\Bigl(\sum_{j\ge2}\phi_j\Bigr)=N-1,
\]
so the AM--GM inequality gives $\Itens\le(1-1/N)^N$, and $(1-1/N)^N<e^{-1}$ because $\log(1-x)<-x$ for $0<x<1$. Equality in AM--GM holds if and only if all products $\theta_i\phi_j$ ($i,j\ge2$) are equal, necessarily to $1/N\ne0$. Fixing $j$ shows that all $\theta_i$ with $i\ge2$ coincide, and similarly for the $\phi_j$; by Lemma~\ref{lem:flat}, $G$ and $H$ are complete. Conversely, for $K_p$ and $K_q$ we have $\theta_i=-1/(p-1)$ and $\phi_j=-1/(q-1)$ for $i,j\ge2$, so every product equals $1/N$.
\end{proof}

\begin{theorem}[Strong product]\label{thm:bound-strong}
For all connected $G,H$,
\[
0<\Istrong(G,H)\le\Bigl(1-\frac{s_Gs_H}{N}\Bigr)^{N}\le e^{-s_Gs_H}\le 1 .
\]
Equality holds in the second inequality if and only if at least one of $G,H$ is complete, and then $\Istrong(G,H)=1$.
\end{theorem}

\begin{proof}
For $i,j\ge2$ we have $-1<\alpha_i,\beta_j<1$ by Lemmas~\ref{lem:topeigen} and~\ref{lem:traces}(3), so every factor $1-\alpha_i\beta_j$ is positive. By Lemma~\ref{lem:traces}, the factors sum to $N-s_Gs_H$, and AM--GM gives the second inequality. The third follows from $1-x\le e^{-x}$, and the last from $s_G,s_H\ge0$.

Suppose equality holds in AM--GM, so $\alpha_i\beta_j=k$ for all $i,j\ge2$. If $k\ne0$, then all $\alpha_i$ ($i\ge2$) are equal, and by Lemma~\ref{lem:flat} $G$ is complete, so $\alpha_i=0$ and $k=0$, a contradiction. Hence $k=0$. If some $\alpha_i\ne0$, then $\beta_j=0$ for all $j\ge2$ and $H$ is complete by Lemma~\ref{lem:flat}; otherwise all $\alpha_i=0$ and $G$ is complete. Conversely, if $G=K_p$ then $\alpha_i=0$ for $i\ge2$, so $\Istrong=1$, while $s_G=0$ makes the bound equal to $1$.
\end{proof}

\begin{theorem}[Cartesian product]\label{thm:bound-cart}
For all connected $G,H$,
\[
\Icart(G,H)\le\Bigl(\frac{2m_G}{p-1}+\frac{2m_H}{q-1}\Bigr)^{N},
\]
with equality if and only if $G$ and $H$ are both complete.
\end{theorem}

\begin{proof}
By Lemma~\ref{lem:traces}, $\sum_{i,j\ge2}(\mu_i+\nu_j)=(q-1)2m_G+(p-1)2m_H$. Apply AM--GM. Equality forces $\mu_i+\nu_j$ to be constant, hence $\mu_2=\cdots=\mu_p$ and $\nu_2=\cdots=\nu_q$, and Lemma~\ref{lem:flat} applies. For $K_p$ and $K_q$ both sides equal $(p+q)^N$.
\end{proof}

Combining these bounds with Theorems~\ref{thm:tensor}, \ref{thm:strong} and~\ref{thm:cartesian} gives the following.

\begin{corollary}\label{cor:tau-bounds}
For all connected $G,H$,
\begin{align*}
\tau(G\times H)&\le P_G^{\,q-1}P_H^{\,p-1}\,\tau(G)\tau(H)\Bigl(1-\frac1N\Bigr)^{N},\\
\tau(G\boxtimes H)&\le Q_G^{\,q-1}Q_H^{\,p-1}\,\tau(G)\tau(H)\,e^{-s_Gs_H},\\
\tau(G\square H)&\le \tau(G)\tau(H)\Bigl(\frac{2m_G}{p-1}+\frac{2m_H}{q-1}\Bigr)^{N}.
\end{align*}
The first and third bounds are attained exactly when both factors are complete. The second is attained exactly when one factor is complete.
\end{corollary}

\begin{remark}
Theorem~\ref{thm:bound-tensor} shows that the tensor interaction factor is uniformly smaller than $e^{-1}$, compared with the trivial bound $2^N$. Theorem~\ref{thm:bound-strong} shows that the strong product never has more spanning trees than $Q_G^{\,q-1}Q_H^{\,p-1}\tau(G)\tau(H)$, the value attained when one factor is complete.
\end{remark}

\section{Relation between the three interaction factors}\label{sec:relate}

\begin{center}
\renewcommand{\arraystretch}{1.4}
\begin{tabular}{@{}llll@{}}
\toprule
Product & Spectral matrix & Prefactor & Interaction factor \\
\midrule
$G\times H$ & $C_G(0)\otimes C_H(0)$ & $P_G^{\,q-1}P_H^{\,p-1}$ & $\prod_{i,j\ge2}(1-\theta_i\phi_j)$ \\
$G\boxtimes H$ & $C_G(1)\otimes C_H(1)$ & $Q_G^{\,q-1}Q_H^{\,p-1}$ & $\prod_{i,j\ge2}(1-\alpha_i\beta_j)$ \\
$G\square H$ & $L_G\otimes I+I\otimes L_H$ & $1$ & $\prod_{i,j\ge2}(\mu_i+\nu_j)$ \\
\bottomrule
\end{tabular}
\end{center}

For general $t$, the matrix $C_G(t)\otimes C_H(t)$ does not correspond to a graph product: the parameter values $t=0$ and $t=1$ are special. Nevertheless the formal interaction factor
\[
\mathcal I_t(G,H)=\prod_{i,j\ge2}\bigl(1-\gamma_i^G(t)\gamma_j^H(t)\bigr)
\]
is related to the Cartesian factor in the limit $t\to\infty$. By \eqref{eq:bridge},
\[
t\bigl(I-C_G(t)\bigr)=(I+D_G/t)^{-1/2}L_G(I+D_G/t)^{-1/2}\longrightarrow L_G\qquad(t\to\infty),
\]
so $t(1-\gamma_i^G(t))\to\mu_i$ by continuity of eigenvalues. Since
\[
1-\gamma_i^G\gamma_j^H=(1-\gamma_i^G)+(1-\gamma_j^H)-(1-\gamma_i^G)(1-\gamma_j^H),
\]
it follows that $t(1-\gamma_i^G(t)\gamma_j^H(t))\to\mu_i+\nu_j$, and hence
\[
\lim_{t\to\infty}t^{N}\,\mathcal I_t(G,H)=\Icart(G,H).
\]
Thus the Cartesian interaction factor is the rescaled large-$t$ limit of the family whose values at $t=0$ and $t=1$ are the tensor and strong interaction factors. This is a statement about a matrix family, not about a family of graphs.

\section{Numerical verification}\label{sec:numerics}

We verified Proposition~\ref{prop:MT} for $t\in\{0,1\}$, Theorems~\ref{thm:tensor}, \ref{thm:strong} and~\ref{thm:cartesian}, and the bounds of Section~\ref{sec:bound} by computing eigenvalues in double precision and comparing with exact cofactor determinants. The test set consisted of the pairs in Table~\ref{tab:tau} and of pairs of connected Erd\H{o}s--R\'enyi graphs on $4$--$7$ vertices. In all cases the relative error of the spectral formulas was below $10^{-9}$, and all bounds held.

\begin{table}[h]
\centering
\caption{Exact spanning-tree counts, which agree with Theorems~\ref{thm:tensor}, \ref{thm:strong} and~\ref{thm:cartesian}.}\label{tab:tau}
\begin{tabular}{@{}llrrr@{}}
\toprule
$G$ & $H$ & $\tau(G\times H)$ & $\tau(G\boxtimes H)$ & $\tau(G\square H)$\\
\midrule
$K_2$ & $K_3$ & $6$ & $1\,296$ & $75$\\
$K_{1,3}$ & $K_3$ & $3\,456$ & $60\,466\,176$ & $37\,632$\\
$P_4$ & $C_5$ & $1\,747\,240$ & $59\,627\,679\,393\,375$ & $140\,503\,005$\\
$P_3$ & $K_{1,4}$ & $0$ & $77\,767\,209$ & $24\,576$\\
$K_{1,3}$ & $P_4$ & $0$ & $748\,336\,600$ & $89\,964$\\
$C_4$ & $K_{1,3}$ & $0$ & $49\,189\,140\,000$ & $2\,332\,800$\\
\bottomrule
\end{tabular}
\end{table}

\begin{table}[h]
\centering
\caption{Interaction factors and the bounds of Theorems~\ref{thm:bound-tensor} and~\ref{thm:bound-strong} (rounded to four decimals).}\label{tab:bounds}
\begin{tabular}{@{}llcccc@{}}
\toprule
$G$ & $H$ & $\Itens$ & $(1-1/N)^N$ & $\Istrong$ & $(1-s_Gs_H/N)^N$\\
\midrule
$K_2$ & $K_3$ & $0.2500$ & $0.2500$ & $1.0000$ & $1.0000$\\
$K_{1,3}$ & $K_3$ & $0.2500$ & $0.3349$ & $1.0000$ & $1.0000$\\
$P_4$ & $C_5$ & $0.0417$ & $0.3520$ & $0.4948$ & $0.6358$\\
$P_3$ & $K_{1,4}$ & $0$ & $0.3436$ & $0.5860$ & $0.6634$\\
$K_{1,3}$ & $P_4$ & $0$ & $0.3464$ & $0.4895$ & $0.5978$\\
$C_4$ & $K_{1,3}$ & $0$ & $0.3464$ & $0.7062$ & $0.7761$\\
\bottomrule
\end{tabular}
\end{table}

The first row attains both bounds, as predicted, since $K_2$ and $K_3$ are complete. In the second row the strong bound is attained because $K_3$ is complete, while the tensor bound is strict because $K_{1,3}$ is not. The zero tensor values correspond to pairs of bipartite factors.

\section{Conclusion}\label{sec:concl}

The shifted normalized matrices $C_G(t)$ turn the tensor product ($t=0$) and the strong product ($t=1$) into Kronecker products. Together with a Matrix--Tree formula for $C_G(t)$, this gives exact spanning-tree formulas for these products with arbitrary connected factors, in the same form as the classical Cartesian formula. The interaction factors admit sharp upper bounds, obtained from explicit trace identities and the AM--GM inequality, and the complete graphs are the extremal cases. A natural further question is whether other products that become Kronecker products after a suitable diagonal shift, or products with more than two factors, can be treated in the same way.

\section*{Acknowledgments}
The author thanks Dr. Mohamed Anwar, Mathematics Department, Faculty of Science, Ain Shams University for carefully reading earlier versions of this manuscript and for valuable comments.

\section*{Declaration of generative AI and AI-assisted technologies in the writing process}
During the preparation of this work the author used Claude (Anthropic) for language editing and for help in identifying related literature. The author checked all statements, proofs, references and numerical values, and takes full responsibility for the content of the publication.

\section*{Funding}
This research did not receive any specific grant from funding agencies in the public, commercial, or not-for-profit sectors.

\section*{Declaration of competing interest}
The author declares that he has no known competing financial interests or personal relationships that could have appeared to influence the work reported in this paper.

\section*{Data availability}
 No data were generated. The code used for the numerical checks in Section~\ref{sec:numerics} is available from the author on request.

\bibliographystyle{elsarticle-num}
\bibliography{references}

\end{document}